\documentclass[12pt,twoside,leqno]{article}
\usepackage{amsmath,amsthm,amssymb}
\usepackage[letterpaper,textwidth=13.5cm,textheight=23.35cm,
            hcentering,top=2.15cm]{geometry}
\usepackage{tikz}
\usepackage{booktabs}
\usepackage[section]{placeins}
\usepackage[colorlinks=true,allcolors=blue]{hyperref}

\numberwithin{equation}{section}
\DeclareMathOperator{\Con}{Con}
\DeclareMathOperator{\con}{con}
\DeclareMathOperator{\cd}{cd}
\DeclareMathOperator{\Ji}{J}
\DeclareMathOperator{\Id}{Id}
\DeclareMathOperator{\Quo}{Quo}
\DeclareMathOperator{\qd}{qd}
\newcommand{\difj}{\mathtt{dif}_{j}}
\newcommand{\difm}{\mathtt{dif}_{m}}
\newcommand{\balpha}{\boldsymbol{\alpha}}
\newcommand{\bbeta}{\boldsymbol{\beta}}
\newcommand{\btheta}{\boldsymbol{\theta}}
\newcommand{\blambda}{\boldsymbol{\lambda}}

\newtheorem*{maintheorem}{Main Theorem}
\newtheorem{lemma}{Lemma}[section]
\newtheorem{corollary}[lemma]{Corollary}
\newcommand{\MainTheorem}{\hyperlink{main-theorem}{\textbf{Main Theorem}}}
\tikzset{
  latold/.style={circle,fill=black,inner sep=1.9pt,outer sep=0pt},
  latnew/.style={circle,draw=black,fill=white,line width=.7pt,
                 inner sep=2.25pt,outer sep=0pt},
  latedge/.style={line width=.65pt}
}

\title{Which finite lattice extensions\\ preserve congruence density?}
\author{G. Gr\"atzer}
\date{}
\hypersetup{pdftitle={Which finite lattice extensions preserve congruence density?},
  pdfauthor={George Grätzer},
  pdfsubject={Finite lattice theory. MSC 2020: 06B10, 06B05},
  pdfkeywords={congruence density, finite lattice, sublattice, congruence extension, compatible quasiorder}}
\begin{document}
\maketitle

\begin{abstract}
The \emph{congruence density} of a finite lattice of order $n$ is its
number of congruences divided by $2^{n-1}$. Let $S$ be a sublattice
of a finite lattice $L$. We prove that the two densities are equal
if and only if every element of $L-S$ is comparable with every
element of $L$, solving a problem proposed by Gábor Czédli. 

The proof counts extensions of a congruence of $S$ after a
single insertion. Suppose the new point subdivides an edge $[a,b]$
of $S$, where $b$ is the only upper cover of $a$ and $a$ is the only
lower cover of $b$. Each congruence separating $a,b$ then has three
extensions, and each congruence identifying them has one. The same
comparability criterion holds for compatible quasiorder density.
\end{abstract}

\section{Introduction}\label{sec:intro}

Start with the four-element square. Add a new top. Each congruence
of the square extends in two ways. We can leave the new top alone
or put it in the block of the old top. The count goes from four to
eight. Start again with the square, and insert a point on one of
its upper edges. We obtain the pentagon, with just five congruences.
What decides whether one more element doubles the count?

A \emph{chain} is an ordered set in which every two elements are comparable.
Write $C_n$ for the chain of order $n$. Its congruences are obtained
by cutting the chain into intervals. Each of its $n-1$ edges may be
cut or retained, so there are $2^{n-1}$ congruences.
Following G.~Cz\'edli \cite{GC25a}, we compare a finite lattice $A$
with the chain of the same order. Write $\Con A$ for its congruence
lattice. The \emph{congruence density} of $A$ is
\begin{equation}\label{eq:density}
 \cd(A)=\frac{|\Con A|}{2^{|A|-1}}.
\end{equation}

\begin{maintheorem}\hypertarget{main-theorem}{}
Let $S$ be a sublattice of a finite lattice $L$. Then
$\cd(L)\leq\cd(S)$. Equality holds if and only if every element of
$L-S$ is comparable with every element of $L$.
\end{maintheorem}

\begin{figure}[htbp]
\centering
\begin{tikzpicture}[x=1cm,y=.72cm]
 \begin{scope}
  \node[latold,label=below:$0$] (z) at (0,0) {};
  \node[latold,label=left:$a$] (a) at (-.78,1) {};
  \node[latold,label=right:$c$] (c) at (.78,1) {};
  \node[latold,label=right:$1$] (o) at (0,2) {};
  \node[latnew,label=right:$w$] (w) at (0,3.1) {};
  \draw[latedge] (z)--(a)--(o)--(w) (z)--(c)--(o);
  \node at (0,-.97) {New top};
 \end{scope}
 \begin{scope}[xshift=4.5cm]
  \node[latold,label=below:$0$] (z) at (0,0) {};
  \node[latold,label=left:$a$] (a) at (-.78,1) {};
  \node[latnew,label=left:$b$] (b) at (-.78,2.05) {};
  \node[latold,label=right:$c$] (c) at (.78,1.52) {};
  \node[latold,label=right:$1$] (o) at (0,3.1) {};
  \draw[latedge] (z)--(a)--(b)--(o) (z)--(c)--(o);
  \node at (0,-.97) {Subdivided edge};
 \end{scope}
\end{tikzpicture}
\caption{Two extensions of the same square $B_2$. The filled vertices form
the square. The hollow vertex raises the congruence count to eight
on the left and to five on the right.}\label{fig:opening}
\end{figure}
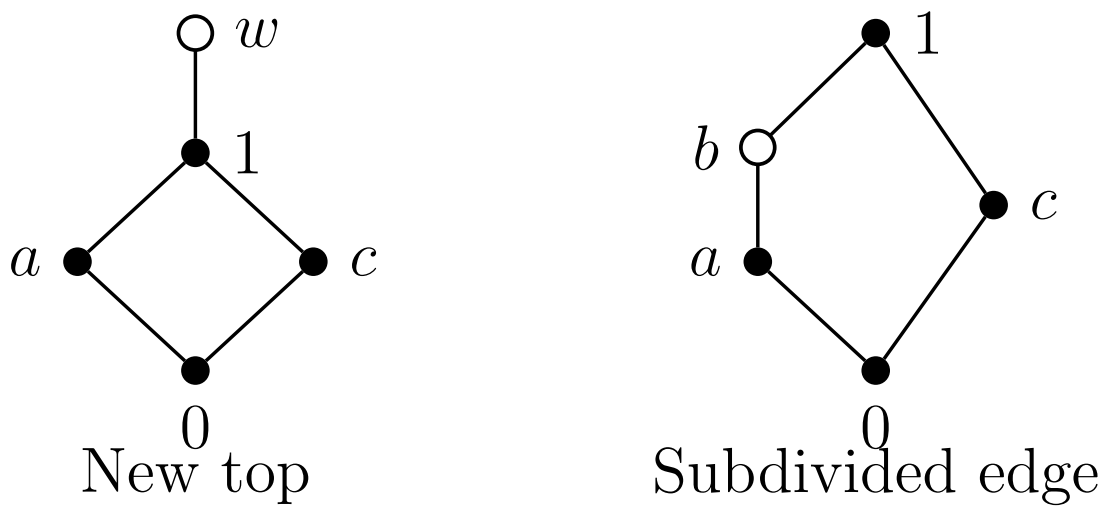

\begin{samepage}
The two extensions of the square in Figure~\ref{fig:opening} have
the same order. On the left the new element lies above the whole
square. On the right it is incomparable with $c$. Their densities
are $8/16$ and $5/16$, respectively. The square itself has density
$4/8$. We shall account for all five congruences of the pentagon
in Section~\ref{sec:examples}.\par
\end{samepage}

It matters that the new points be comparable with one another.
Take just the bottom and the top of the square for $S$. Each of the
two omitted atoms is comparable with both points of $S$. The atoms
are incomparable with each other. Here $S$ is a chain of density
one, and $L$ has density $1/2$.

\subsection*{What does the sharp bound tell us?}
Gábor Czédli asked whether $\cd(L)\leq\cd(S)$ for every sublattice
$S$ of a finite lattice $L$. He proved the inequality when $L$ is
modular, when every edge of $S$ remains an edge of $L$, and when
there is a sequence of sublattices from $S$ to $L$ adding one
element at a time \cite[p.~32 and Theorem~2.1]{GC25a}. My companion
paper \cite{GratzerBound}, referred to as Part~I, proves the
inequality in full. An earlier preprint \cite{GratzerPreprint}
treats the bound and its equality question together.

As in my companion paper, let $j(A)$ count the \emph{join-reducible} elements
of $A$, those that are joins of two strictly smaller elements.
Let $m(A)$ count the \emph{meet-reducible} elements, defined dually.
For an inclusion $S\subseteq L$, put
\begin{align*}
 \difj&=j(L)-j(S),\\
 \difm&=m(L)-m(S).
\end{align*}
Joins and meets of elements of $S$ keep their values in $L$.
Thus both differences are nonnegative. The Main Theorem of the companion paper
states that
\begin{equation}\label{eq:companion-bound}
 \cd(L)\leq 2^{-\max(\difj,\difm)}\cd(S).
\end{equation}

Equality of the two densities forces both differences to be zero.
The square and the pentagon show what remains to be proved.
In each lattice the top is the only join-reducible element and the
bottom the only meet-reducible element. Thus both differences are
zero for $B_2\subset N_5$, although the density drops. As a
second example, take $S$ to consist of a single point. Its density
is one. If $L$ contains incomparable elements, their join is
join-reducible, and \eqref{eq:companion-bound} gives $\cd(L)\leq1/2$.
If $L$ is a chain, its density is one.

\subsection*{How the proof works}
First suppose that $L$ has just one new element $c$. Fix a congruence of
$S$. An extension is determined by the block of $c$. Sometimes there
are three possible blocks, and sometimes there are none. We work out
these possibilities in small lattices before proving the one-element
lemma. Its most delicate case occurs when an edge is subdivided and its lower
endpoint has just one upper cover and its upper endpoint has just one
lower cover in $S$. A congruence separating
the endpoints then has three extensions. One identifying them has only
one. We compare the sizes of these two families.

Now suppose that several elements have been added and that the
densities agree. The sharp bound tells us enough to delete \emph{any}
chosen element $c$ of $L-S$ and still have a sublattice. Its density
lies between the two given densities, so it too has the same density.
The one-element lemma now tests $c$ in the whole of $L$. This is the
step that allows us to compare two new elements as well as a new
element and an old one.

\subsection*{Use of AI}
AI assisted with the exposition, the block argument in
Lemma~\ref{lem:one-element}, and a computational check of the
\MainTheorem. The check took one representative from each of the $1{,}378$
isomorphism classes of lattices of order at most nine. It enumerated the set
partitions and tested compatibility with meet and join to count
congruences. In each lattice it tested every nonempty proper subset
closed under the two operations. Of the $223{,}311$ inclusions,
$2{,}376$ had equal densities. In every inclusion the equality test
agreed with the comparability criterion.

\section{Insertions that preserve density}\label{sec:gluing}

All lattices in this paper are finite. A sublattice is a nonempty
subset closed under meet and join. We write $0_A$ and $1_A$ for the
bottom and top of $A$. The bottom and top of a sublattice
may differ from those of $A$.

For $a\leq b$ in $A$, the interval $[a,b]$ consists of the elements
$x$ with $a\leq x\leq b$. For $a<b$, write $a\prec_A b$ if no element of $A$ lies
strictly between $a$ and $b$. We say that $b$ \emph{covers} $a$,
and call $[a,b]$ a \emph{prime interval}, or an \emph{edge}.
A \emph{diagram} draws the edges with their larger endpoints above
their smaller endpoints. A path going up from $a$ to $b$ represents
a \emph{covering chain} $a=c_0\prec_A c_1\prec_A\cdots\prec_A c_t=b$.

A \emph{congruence} $\btheta$ is an equivalence relation compatible
with meet and join. Its classes are called \emph{blocks}. We write
$[x]_{\btheta}$ for the block of $x$ and say that $\btheta$
\emph{collapses} an edge if its endpoints belong to the same block.
Blocks are convex. Indeed, if $a\leq x\leq b$ and
$a\equiv b\pmod{\btheta}$, then meeting both sides with $x$ gives
$a\equiv x\pmod{\btheta}$.

In a chain, the blocks are therefore intervals. Conversely, cut a
chain into intervals at any chosen edges. The map sending each
element to its interval preserves minimum and maximum, so its
kernel is a congruence. Thus the collapsed edges can be prescribed
independently. This gives $2^{n-1}$ congruences on $C_n$, including
one on $C_1$.

\subsection*{Gluing two lattices}
In the \emph{glued sum} $A\mathbin{\dot{+}}B$, we identify $1_A$
with $0_B$ and place every element of $A$ below every element of
$B$. Call the common element $v$. How much of a congruence on
the sum can we see in its two restrictions? Only a pair with one
member in each factor needs checking. If $x\in A$ and $y\in B$,
then $x\leq v\leq y$. Convexity gives the forward implication in
\begin{align*}
 x\equiv y\pmod{\btheta}
 \text{ is equivalent to }
 x\equiv v\pmod{\btheta}
 \ \text{ and }\
 v\equiv y\pmod{\btheta}.
\end{align*}
Transitivity gives the converse. The two restrictions therefore
determine $\btheta$.

Every pair of restrictions occurs. To see this, take
$\balpha\in\Con A$ and $\bbeta\in\Con B$. Map $x\in A$ to
$(x,0_B)$ and $y\in B$ to $(1_A,y)$. The two copies meet at
$(1_A,0_B)$. A point of the first copy lies below every point of
the second, so their union is a sublattice of $A\times B$
isomorphic to the glued sum. The product congruence
$\balpha\times\bbeta$ compares the first coordinates modulo
$\balpha$ and the second coordinates modulo $\bbeta$. Its
restriction to the union gives the required congruence. In
terms of blocks, the only gluing is at $v$, where we join the
$\balpha$-block of $1_A$ to the $\bbeta$-block of $0_B$.

We have counted each congruence of the sum once. The order of the
sum is $|A|+|B|-1$, since $v$ is counted once. It follows that
\begin{align}
 |\Con(A\mathbin{\dot{+}}B)|&=|\Con A|\,|\Con B|,\notag\\
 \cd(A\mathbin{\dot{+}}B)&=\cd(A)\cd(B).
 \label{eq:glued-sum}
\end{align}

\subsection*{Where can we insert a chain?}
We can put a chain below $0_S$ or above $1_S$ by taking a glued
sum. Since a chain has density one, the density of $S$ is
preserved. There is also a place to look inside the diagram.
Suppose that $a\prec_S b$ and that every element of $S$ is at
most $a$ or at least $b$. Then $S$ has three factors,
\begin{align*}
 S=[0_S,a]\mathbin{\dot{+}}[a,b]\mathbin{\dot{+}}[b,1_S].
\end{align*}
Insert $t\geq1$ elements on the middle edge to obtain $L$. The
middle factor grows from $C_2$ to $C_{t+2}$. By
\eqref{eq:glued-sum}, the congruence count grows by $2^t$, and
$\cd(L)=\cd(S)$. Every new element is comparable with every
element of $L$.

This describes every interior position for a single new element
$c$ comparable with all of $S$. Indeed, the old elements below $c$
have a largest member $a$, their join in $S$. This join is at
most $c$ because $c$ is an upper bound. It lies in $S$, so $a<c$. Dually, the old
elements above $c$ have a least member $b$. Each old element is at
most $a$ or at least $b$, so $a\prec_S b$. For example, either upper
edge of the square fails this test. The other atom is neither below
its lower endpoint nor above its upper endpoint.

Even on an edge that passes the test, the factor $2^t$ describes
the total count. To see what happens to one congruence of $S$, fix
its restrictions to the two outside factors. On the old middle
edge it can identify $a$ with $b$ or separate them. In the first
case all $t+1$ new edges must collapse, by convexity. There is one
extension. In the second case we may choose any subset of the
$t+1$ edges to collapse except the full set. There are
$2^{t+1}-1$ extensions. The two old congruences together have
$2^{t+1}$ extensions, exactly $2^t$ apiece on average.

\subsection*{Two squares and three insertions}
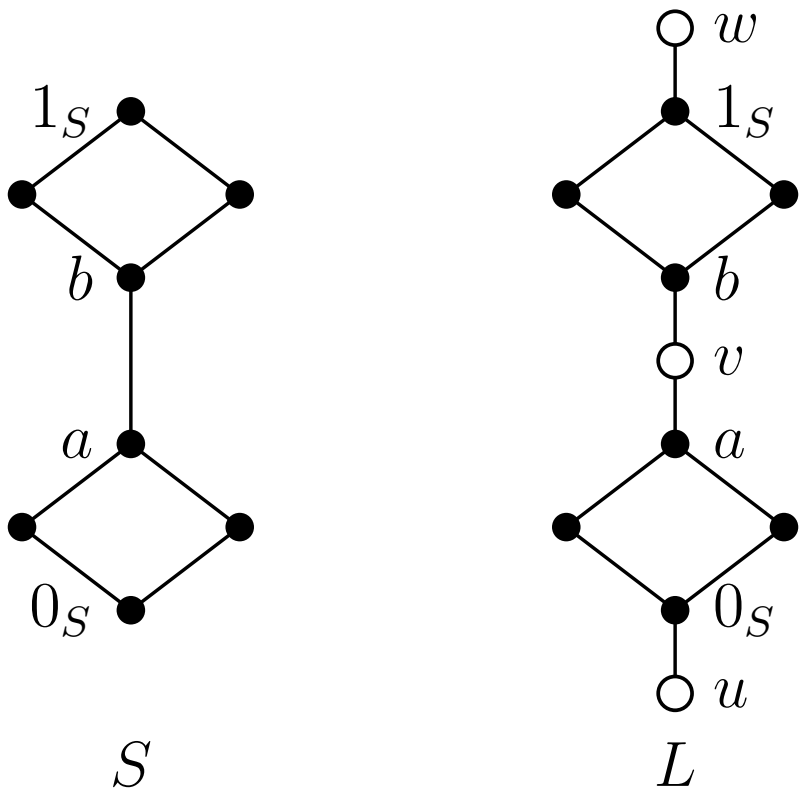
\begin{figure}[htbp]
\centering
\begin{tikzpicture}[x=1cm,y=.55cm]
 \begin{scope}
  \coordinate (z) at (0,1);
  \coordinate (p) at (-.72,2);
  \coordinate (q) at (.72,2);
  \coordinate (a) at (0,3);
  \coordinate (b) at (0,5);
  \coordinate (r) at (-.72,6);
  \coordinate (s) at (.72,6);
  \coordinate (t) at (0,7);
  \draw[latedge] (z)--(p)--(a)--(b)--(r)--(t)
                  (z)--(q)--(a) (b)--(s)--(t);
  \foreach \i in {z,p,q,a,b,r,s,t} \node[latold] at (\i) {};
  \node[left=3pt] at (z) {$0_S$};
  \node[left=3pt] at (a) {$a$};
  \node[left=3pt] at (b) {$b$};
  \node[left=3pt] at (t) {$1_S$};
  \node at (0,-.85) {$S$};
 \end{scope}
 \begin{scope}[xshift=3.6cm]
  \coordinate (u) at (0,0);
  \coordinate (z) at (0,1);
  \coordinate (p) at (-.72,2);
  \coordinate (q) at (.72,2);
  \coordinate (a) at (0,3);
  \coordinate (v) at (0,4);
  \coordinate (b) at (0,5);
  \coordinate (r) at (-.72,6);
  \coordinate (s) at (.72,6);
  \coordinate (t) at (0,7);
  \coordinate (w) at (0,8);
  \draw[latedge] (u)--(z)--(p)--(a)--(v)--(b)--(r)--(t)--(w)
                  (z)--(q)--(a) (b)--(s)--(t);
  \foreach \i in {z,p,q,a,b,r,s,t} \node[latold] at (\i) {};
  \foreach \i in {u,v,w} \node[latnew] at (\i) {};
  \node[right=3pt] at (u) {$u$};
  \node[right=3pt] at (z) {$0_S$};
  \node[right=3pt] at (a) {$a$};
  \node[right=3pt] at (v) {$v$};
  \node[right=3pt] at (b) {$b$};
  \node[right=3pt] at (t) {$1_S$};
  \node[right=3pt] at (w) {$w$};
  \node at (0,-.85) {$L$};
 \end{scope}
\end{tikzpicture}
\caption{The filled vertices form $S$. Each hollow vertex is
comparable with every element of $L$. The two squares are the same
in both diagrams.}\label{fig:glue}
\end{figure}

Figure~\ref{fig:glue} puts all three positions in one diagram.
In $S$, the edge $[a,b]$ connects two squares. To obtain $L$,
insert $v$ on this edge, put $u$ below $0_S$, and put $w$ above
$1_S$.

\begin{figure}[htbp]
\centering
\begin{tikzpicture}[x=.8cm,y=.62cm]
  \foreach \dx/\which/\name in
    {0/0/Equality,3.8/1/{$0\equiv a$},7.6/2/{$a\equiv1$},11.4/3/Universal}{
   \begin{scope}[shift={(\dx,0)}]
    \coordinate (z) at (0,0);
    \coordinate (a) at (-.77,1.08);
    \coordinate (c) at (.77,1.08);
    \coordinate (t) at (0,2.16);
    \draw[line width=.42pt] (z)--(a)--(t)--(c)--cycle;
    \ifodd\which
      \draw[line width=2.1pt] (z)--(a) (c)--(t);
    \fi
    \ifnum\which>1
      \draw[line width=2.1pt] (z)--(c) (a)--(t);
    \fi
    \node[latold,label={[font=\small]below:$0$}] at (z) {};
    \node[latold,label={[font=\small]left:$a$}] at (a) {};
    \node[latold,label={[font=\small]right:$c$}] at (c) {};
    \node[latold,label={[font=\small]above:$1$}] at (t) {};
    \node at (0,-1.28) {\small \name};
   \end{scope}
  }
\end{tikzpicture}
\caption{The four congruences of $B_2$. A thick edge has its
endpoints in the same block. In each middle diagram the two thick
edges give the two blocks.}\label{fig:square-congruences}
\end{figure}
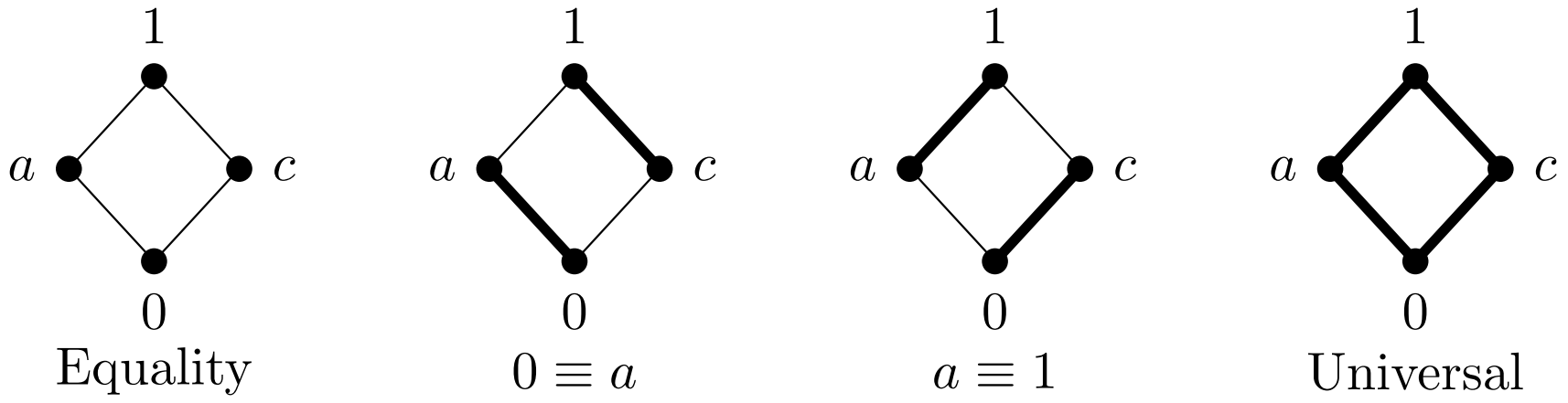

Figure~\ref{fig:square-congruences} shows the four congruences of a square. Collapsing either edge at the
bottom forces the opposite edge to collapse, by joining with the
other atom. Meeting gives the reverse implication. We can collapse
neither pair, either pair alone, or both pairs. The two choices
with one pair collapsed are the kernels of the coordinate
projections $B_2=C_2\times C_2\to C_2$. These exhaust the
possibilities. Indeed, any two congruent elements are congruent to
their meet, and every edge on a covering chain from that meet to
either element collapses.

The two squares therefore contribute four congruences each in
both diagrams. The connecting edge contributes two in $S$ and its
subdivision contributes four in $L$. The new edges at the ends
each contribute two more choices. Reading the factors from bottom
to top gives
\begin{align*}
 |\Con S|&=4\cdot2\cdot4=32,\\
 |\Con L|&=2\cdot4\cdot4\cdot4\cdot2=256.
\end{align*}
The orders are eight and eleven, respectively. Both densities are
$1/4$.

\section{Counting extensions in small lattices}\label{sec:examples}

Let $S$ be a sublattice of $L$. An \emph{extension} of
$\balpha\in\Con S$ is a congruence of $L$ whose restriction to
$S$ is $\balpha$. Write $e(\balpha)$ for the number of its
extensions. Each congruence of $L$ has exactly one restriction, so
\begin{equation}\label{eq:sum-ext}
  |\Con L|=\sum_{\balpha\in\Con S}e(\balpha).
\end{equation}
Suppose that $L$ has one more element than $S$. The denominator
in the density doubles. Thus $\cd(L)=\cd(S)$ if and only if the
average of the numbers $e(\balpha)$ is two.

What can we say about an individual summand? Insert $c$ between
the endpoints of the two-element chain $S=\{0,1\}$. The equality
congruence has three extensions. We may leave $c$ alone, put it
with $0$, or put it with $1$. The universal congruence has one
extension, since a block containing $0$ and $1$ contains $c$.
The average is exactly two.

\subsection*{Three successive insertions}

\begin{figure}[htbp]
\centering
\begin{tikzpicture}[x=1cm,y=.87cm]
 \begin{scope}
  \node[latold,label=left:$0$] (z) at (0,0) {};
  \node[latold,label=left:$a$] (a) at (0,1.36) {};
  \node[latold,label=left:$1$] (t) at (0,2.72) {};
  \draw[latedge] (z)--(a)--(t);
  \node at (0,-.68) {$C_3$};
 \end{scope}
 \begin{scope}[xshift=2.5cm]
  \node[latold,label=left:$0$] (z) at (0,0) {};
  \node[latold,label=left:$a$] (a) at (-.55,1.36) {};
  \node[latnew,label=right:$c$] (c) at (.55,1.36) {};
  \node[latold,label=left:$1$] (t) at (0,2.72) {};
  \draw[latedge] (z)--(a)--(t) (z)--(c)--(t);
  \node at (0,-.68) {$B_2$};
 \end{scope}
 \begin{scope}[xshift=5.35cm]
  \node[latold,label=left:$0$] (z) at (0,0) {};
  \node[latold,label=left:$a$] (a) at (-.55,.91) {};
  \node[latnew,label=left:$b$] (b) at (-.55,1.81) {};
  \node[latold,label=right:$c$] (c) at (.55,1.36) {};
  \node[latold,label=left:$1$] (t) at (0,2.72) {};
  \draw[latedge] (z)--(a)--(b)--(t) (z)--(c)--(t);
  \node at (0,-.68) {$N_5$};
 \end{scope}
 \begin{scope}[xshift=8.2cm]
  \node[latold,label=left:$0$] (z) at (0,0) {};
  \node[latold,label=left:$a$] (a) at (-.55,.68) {};
  \node[latnew,label=left:$d$] (d) at (-.55,1.36) {};
  \node[latold,label=left:$b$] (b) at (-.55,2.04) {};
  \node[latold,label=right:$c$] (c) at (.55,1.36) {};
  \node[latold,label=left:$1$] (t) at (0,2.72) {};
  \draw[latedge] (z)--(a)--(d)--(b)--(t) (z)--(c)--(t);
  \node at (0,-.68) {$N_6$};
 \end{scope}
\end{tikzpicture}
\caption{In each diagram after the first, the hollow vertex is new and
the filled vertices form the preceding lattice. The densities are
$1$, $1/2$, $5/16$, and $7/32$.}
\label{fig:sequence}
\end{figure}
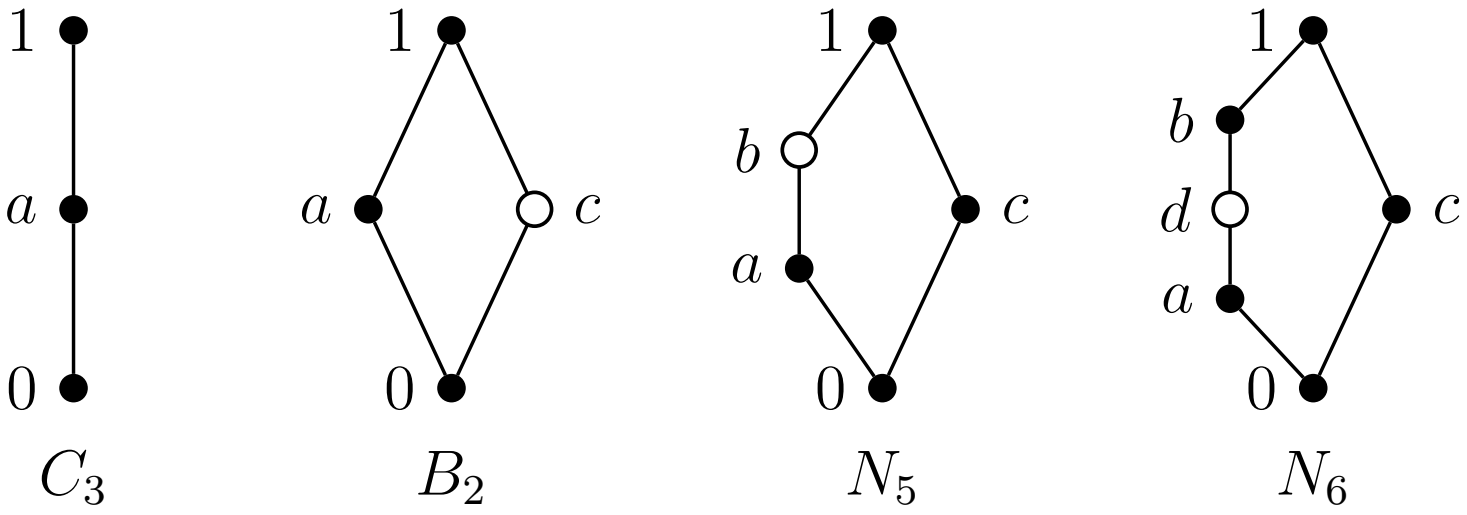

In Figure~\ref{fig:sequence}, start with the chain $0<a<1$.
Adjoin $c$ to make a square. Insert $b$ on the edge $[a,1]$,
then $d$ on the edge $[a,b]$. At each step we ask which block,
if any, can receive the new element.

\emph{From $C_3$ to $B_2$.}
The square has four congruences. Equality and the universal
congruence restrict to equality and the universal congruence of
the chain. Read the two middle diagrams in Figure~\ref{fig:square-congruences}. Their blocks are
\begin{align*}
 &\{0,a\},\quad \{c,1\},\\
 &\{0,c\},\quad \{a,1\}.
\end{align*}
Erase $c$ from each partition. The first restriction collapses
only $[0,a]$, the second only $[a,1]$. We have obtained all
four congruences of the chain, each exactly once. The count
stays at four, and the density drops from $1$ to $1/2$.

\smallskip
\noindent\emph{From $B_2$ to $N_5$.}
First extend the equality congruence of the square. The new element
$b$ may stand alone or form a block $\{a,b\}$. The second choice
gives a congruence because $a$ and $b$ have the same meet $0$ and
the same join $1$ with $c$, and $\{a,b\}$ is an interval on the
other arm. These two choices exhaust the possibilities.
Identifying $b$ with $1$ would identify $0$ with $c$ by meeting
with $c$. Identifying $b$ with $0$ would put $a$ in the block
of $0$ by convexity. Finally, identifying $b$ with $c$ and
meeting with $b$ would identify $b$ with $0$.

Now take the first of the two displayed partitions of the square.
It identifies $c$ with $1$. Meeting this pair with $b$ forces
$b$ into the block of $0$. The second partition identifies
$0$ with $c$. Joining this pair with $b$ forces $b$ into the block
of $1$. Both prescribed extensions exist. Indeed, the map from the
pentagon to the square sending $b$ to $a$ and fixing the square
preserves meet and join. It preserves order on the long arm, and
$a$ and $b$ have the same meet and join with $c$. Taking inverse
images of the old blocks therefore gives the required partitions.
The universal congruence extends uniquely by convexity. The count
is $2+1+1+1=5$.

\smallskip
\noindent\emph{From $N_5$ to $N_6$.}
Here the subdivided edge is $[a,b]$. The equality congruence of
the pentagon has three extensions. We may leave $d$ alone, put it
with $a$, or put it with $b$. Each of the last two partitions is
the kernel of the map that fixes $N_5$ and sends $d$ to the chosen
endpoint. As before, the map preserves order on the long arm and
preserves meets and joins with $c$. Putting $d$ with $0$ or $1$
would identify two old elements by convexity. Putting $d$ with
$c$ and meeting with $d$ would put $d$ with $0$.

Every other congruence of $N_5$ identifies $a$ with $b$, as the
preceding count shows. Convexity forces $d$ into their common
block. Taking inverse images under the map sending $d$ to $a$
gives this extension. Thus the four remaining congruences each
extend once. The count rises from five to seven. Even though one
congruence has three extensions, the average is only $7/5$.

\subsection*{A congruence with no extension}

Start again with $B_2$, and this time adjoin a third atom $u$,
obtaining the diamond $M_3$. Try to extend the congruence with
blocks $\{0,a\}$ and $\{c,1\}$. In an extension, $c\equiv1$.
Meeting this pair with $u$ gives $0\equiv u$. Joining the latter
pair with $a$ gives $a\equiv1$, contradicting the prescribed
restriction. Interchanging $a$ and $c$ excludes the other
two-block congruence.

The equality congruence of the square extends only to equality.
In fact, identifying $u$ with $0$ and joining with $a$ would
identify $1$ with $a$. Dually, identifying $u$ with $1$ and
meeting with $a$ would identify $0$ with $a$. Identifying $u$
with either old atom and meeting with $u$ would identify $u$
with $0$. This leaves $u$ in a block by itself. The universal
congruence again extends once by convexity. Thus $M_3$ has two
congruences. Table~\ref{tab:small-extensions} records all four
counts.

\begin{table}[htbp]
\centering
\caption{The number of extensions of each congruence of $S$ to $L$.
A dash means that $S$ has no congruence of that description.}
\label{tab:small-extensions}
\smallskip
\begin{tabular}{@{}lcccc@{}}
\toprule
Sublattice $S$ & $C_3$ & $B_2$ & $B_2$ & $N_5$\\
Lattice $L$    & $B_2$ & $N_5$ & $M_3$ & $N_6$\\
\midrule
Equality                  & 1 & 2 & 1 & 3 \\
Two blocks, $0\equiv a$   & 1 & 1 & 0 & 1 \\
Two blocks, $a\equiv1$    & 1 & 1 & 0 & 1 \\
Only nonsingleton block $\{a,b\}$ & --- & --- & --- & 1 \\
Universal                 & 1 & 1 & 1 & 1 \\
\midrule
Total                     & 4 & 5 & 2 & 7 \\
\bottomrule
\end{tabular}
\end{table}

\subsection*{How small can the loss be?}

Continue lengthening the left arm in Figure~\ref{fig:sequence}.
For $s\geq1$, let $A_s$ have one arm $0<x_1<\cdots<x_s<1$ and
the other arm $0<c<1$, with $c$ incomparable with every $x_i$.
The first three lattices in this family are $B_2$, $N_5$, and
$N_6$. We count their congruences for all $s$ at once.

If $0,c,1$ lie in different blocks, none of the $x_i$ can belong
to those blocks. Indeed, $x_i\equiv0$ forces $1\equiv c$ by joining
with $c$, and $x_i\equiv1$ forces $0\equiv c$ by meeting with $c$.
If $x_i\equiv c$, meeting with $x_i$ gives $x_i\equiv0$.
We may partition the chain $x_1<\cdots<x_s$ into intervals in
any way. The partition respects the operations on the long arm,
and all the $x_i$ have the same meet and join with $c$. Thus we
obtain one congruence for each choice of cuts at the $s-1$
internal edges.

If $0\equiv c$, joining with $x_i$ gives $x_i\equiv1$ for every
$i$. This gives two blocks or the universal congruence. The
two-block partition is a congruence. Send $0,c$ to the bottom of
$C_2$ and all other elements to the top. The map preserves order
on each arm and preserves the meet and join of $c$ with every
$x_i$. Dually, $c\equiv1$ gives the other two-block congruence
or the universal congruence. Finally, $0\equiv1$ already forces
the universal congruence. Hence
\begin{align*}
 |\Con A_s|&=2^{s-1}+3,\\
 \cd(A_s)&=\frac18+\frac{3}{2^{s+2}}.
\end{align*}
Subdividing an edge of the long arm gives $A_{s+1}$. The
congruence count falls short of doubling by exactly three,
regardless of $s$. In terms of densities,
\[
 \frac{\cd(A_{s+1})}{\cd(A_s)}
   =\frac{2^s+3}{2^s+6}.
\]
Each ratio is strictly less than $1$, and the ratios tend to $1$.
Thus no constant $k<1$ satisfies $\cd(L)\leq k\cd(S)$ for every
one-element inclusion with $\cd(L)<\cd(S)$.

\section{Adjoining one element}\label{sec:one}

In Figure~\ref{fig:sequence}, the newly adjoined element is called
$c$ in the square, $b$ in the pentagon, and $d$ in the last lattice.
For the general argument, call it $c$ throughout. Fix a
congruence of the old lattice. To specify an extension, it suffices
to say which old elements belong to the block of $c$. What does the position of $c$ tell us
about this block?

\begin{lemma}\label{lem:one-element}
Let $S=L-\{c\}$ be a nonempty sublattice of a finite lattice $L$.
Then $\cd(L)=\cd(S)$ if and only if $c$ is comparable with every
element of $L$. If $c$ is neither the least nor the greatest element
of $L$, it has a unique lower cover $a$ and a unique upper cover $b$
in $L$. If $a<x<b$ for some $x\in S$, then
\[
   \cd(L)\leq\tfrac12\cd(S).
\]
\end{lemma}

\begin{proof}
Put $n=|\Con S|$. Recall that $e(\balpha)$ counts the extensions to
$L$ of a congruence $\balpha$ of $S$. Since $|L|=|S|+1$,
\begin{equation}\label{eq:one-ratio}
 \frac{\cd(L)}{\cd(S)}=\frac{|\Con L|}{2n}.
\end{equation}
Thus we must decide when the sum of the $e(\balpha)$ is $2n$.

\smallskip
\noindent\emph{Locating the new element.}
If $c=0_L$, glue a two-element chain below $S$ to obtain $L$.
The chain contributes a factor of two to the congruence count.
The same argument applies at the top. In either case
$|\Con L|=2n$, and $c$ is comparable with every element of $L$.

Suppose that $0_L<c<1_L$. Since $L$ is finite, $c$ has at least
one lower cover. Two distinct lower covers would be incomparable,
and their join would be $c$. Both covers belong to $S$, so this
would contradict closure of $S$ under join. Thus $c$ has a unique
lower cover $a$. Dually it has a unique upper cover~$b$.
A covering chain from any $z<c$ up to $c$ ends with $a\prec_L c$.
The dual observation applies above $c$. Hence
\begin{align*}
 z<c&\text{ implies that } z\leq a,\\
 z>c&\text{ implies that } z\geq b.
\end{align*}

If $c$ is comparable with every element of $L$, these two
observations describe all of $S$. It consists of the interval
$[0_L,a]$, the edge $a\prec_S b$, and the interval $[b,1_L]$,
glued in this order. To obtain $L$ we replace the middle factor
$C_2$ by the chain $a<c<b$. Its contribution to the congruence
count goes from two to four. The two outside factors give the
same counts as before, so $|\Con L|=2n$.

For the rest of the proof, fix an element of $S$ incomparable with
$c$. We shall prove that $|\Con L|<2n$.

\smallskip
\noindent\emph{Three possible placements.}
Let $\btheta$ extend $\balpha\in\Con S$.
If $\balpha$ identifies $a$ and $b$, convexity puts $c$ in their
common block. This determines the entire partition, so
$e(\balpha)\leq1$.

Now suppose that $\balpha$ separates $a$ and $b$. If $c$ is
congruent to some $z<c$, then $z\leq a<c$. Convexity puts $c$
in the block of $a$. Dually, an identification with an element
above $c$ puts $c$ in the block of $b$. What if
$c\equiv z\pmod{\btheta}$ with $z$ incomparable with $c$?
Meeting and joining with $c$ puts $c\wedge z$, $c$, and $c\vee z$
in one block. Since the first lies strictly below $c$ and the
last lies strictly above $c$, this block would contain both $a$
and $b$. Thus there are at most three choices. We can leave $c$
alone, put it in the block of $a$, or put it in the block of $b$.
Each choice specifies a partition. It remains to test compatibility.

\smallskip
\noindent\emph{Case~1. There is an $x\in S$ with $a<x<b$.}
The insertion from $C_3$ to $B_2$ in Figure~\ref{fig:sequence}
realizes this case. The cover properties give
$x\not\leq c$ and $c\not\leq x$. Thus $c\wedge x<c$, and so
$c\wedge x\leq a$. Since $a$ is a common lower bound, equality
holds. The dual argument gives the join. We have
\begin{align*}
 c\wedge x&=a,\\
 c\vee x&=b.
\end{align*}
Consequently $a,c,x,b$ form a square sublattice. For every extension
$\btheta$ of $\balpha$, its opposite sides give the equivalences
\begin{align*}
 c\equiv a\pmod{\btheta}
  &\text{ is equivalent to } b\equiv x\pmod{\balpha},\\
 c\equiv b\pmod{\btheta}
  &\text{ is equivalent to } a\equiv x\pmod{\balpha}.
\end{align*}
For the first equivalence, join the left-hand pair with $x$ and
meet the right-hand pair with $c$. For the second, meet the
left-hand pair with $x$ and join the right-hand pair with $c$.

If $\balpha$ separates $a,b$, the tests on the right specify
which of the three placements is possible. For example, if $x$
belongs to neither endpoint block, both tests fail, so $c$ must
stand alone. If $\balpha$ identifies $a,b$, convexity has already
specified the placement. Thus each $\balpha$ has at most one
extension. Summing gives $|\Con L|\leq n$, and
\eqref{eq:one-ratio} gives the asserted factor $1/2$.

For the two remaining cases, there is no $x\in S$ strictly
between $a$ and~$b$. Thus $a\prec_S b$ and the insertion divides
this edge. Cz\'edli's Edge Division Lemma
\cite[Lemma~4.4]{GC25a} gives $\cd(L)\leq\cd(S)$ in this case. To
prove strict inequality, we inspect the covers at the ends of
the old edge.

\smallskip
\noindent\emph{Case~2. In $S$, the element $a$ has another upper cover 
or the element $b$ has another lower cover.}
Suppose first that $a$ has an upper cover $d\ne b$ in $S$.
The distinct upper covers $b,d$ of $a$ have meet $a$. Also,
$d\not\leq c$, since otherwise $d\leq a$. Therefore
$c\vee d>c$, whence $c\vee d\geq b$. It follows that
$c\vee d=b\vee d$.

Could an extension of a congruence separating $a,b$ put $c$ in
the block of~$a$? Joining $c\equiv a$ with $d$ would give
$b\vee d\equiv d$. Meeting this pair with $b$ would give
$b\equiv b\wedge d=a$. Thus this placement is impossible.

At the other end, let $d\ne a$ be a lower cover of $b$ in $S$.
Then $a\vee d=b$. Since $d\not\geq c$, we have
$c\wedge d<c$, so $c\wedge d\leq a$ and
$c\wedge d=a\wedge d$. If an extension identified $c$ with $b$,
meeting with $d$ would give $a\wedge d\equiv d$. Joining with $a$
would give $a\equiv a\vee d=b$. Here putting $c$ in the block of
$b$ is impossible when $\balpha$ separates $a,b$. This is what
happens at the top of the subdivided edge in $B_2 \subset  N_5$.

In either event, a separating congruence has at most two extensions.
An identifying congruence has at most one, and we know at least
one such congruence, the universal congruence. Therefore
\[
 |\Con L|\leq 2(n-1)+1<2n .
\]

\smallskip
\noindent\emph{Case~3. In $S$, the element $b$ is the only upper cover of the element $a$, and the element $a$ is the only lower cover of the element $b$.}
The middle edge of the pentagon in Figure~\ref{fig:sequence} is
an example. Write $N_0$ for the number of congruences of $S$
separating $a,b$, and $N_1$ for the number identifying them.
We shall prove the exact count
\begin{equation}\label{eq:case-three-count}
 |\Con L|=3N_0+N_1.
\end{equation}
Since $n=N_0+N_1$, doubling the count would give $2N_0+2N_1$.
Thus we must also show that $N_1>N_0$.

\smallskip
\noindent\emph{Why do all three placements work?}
In $S$, every element strictly above $a$ is at least $b$,
and every element strictly below $b$ is at most $a$.
An old element $z$ outside $[0_S,a]$ and $[b,1_S]$ is therefore
incomparable with both endpoints. Then $a\vee z>a$,
so $a\vee z\geq b$. This yields $a\vee z=b\vee z$.
Dually, $a\wedge z=b\wedge z$. Since $a<c<b$, isotonicity gives
\begin{align*}
 a\vee z&=c\vee z=b\vee z,\\
 a\wedge z&=c\wedge z=b\wedge z.
\end{align*}

Define $f\colon L\to S$ by fixing $S$ and sending $c$ to $a$.
Define $g$ in the same way, sending $c$ to $b$. Both maps preserve
meet and join. Only a pair consisting of $c$ and an old element
$z$ needs checking. If $z\leq a$ or $z\geq b$, the elements
$z,a,c,b$ form a chain and both maps preserve their order.
For all other $z$, the displayed identities give the claim.

For $h=f$ or $g$, define a congruence $\balpha_h$ of $L$ by
\[
 u\equiv v\pmod{\balpha_h}
 \text{ is equivalent to } h(u)\equiv h(v)\pmod{\balpha}.
\]
Compatibility follows because $h$ preserves both operations.
Since $h$ fixes $S$, this is an extension of $\balpha$.
If $\balpha$ separates $a,b$, the first extension puts $c$ with
$a$, and the second puts it with $b$. Their intersection is a
third extension, in which $c$ stands alone. Indeed, an old
element in its block would have to be congruent in $S$ both to
$a$ and to $b$. If $\balpha$ identifies $a,b$, the two extensions
coincide, and convexity forces this placement. This proves
\eqref{eq:case-three-count}.

\smallskip
\noindent\emph{Why are there more identifying congruences?}
Let $\bbeta$ be the partition of $S$ with $\{a,b\}$ as its only
nonsingleton block. It is a congruence. For $z\leq a$, meeting
$a,b$ with $z$ gives $z$ both times, and joining gives $a,b$.
The dual check works for $z\geq b$. For all remaining $z$, we
just saw that both joins agree and both meets agree.

Take a separating congruence $\balpha$. Its block of $a$ lies
entirely in $[0_S,a]$. Indeed, if $z\equiv a$ and $z\not\leq a$,
then $a\vee z>a$, so $a\leq b\leq a\vee z$. But joining
$z\equiv a$ with $a$ gives $a\vee z\equiv a$. Convexity would
identify $a$ and $b$. Dually the block of $b$ lies entirely in
$[b,1_S]$.

Associate to $\balpha$ the identifying congruence
$\balpha\vee\bbeta$. What happens to the blocks? The join of two
congruences connects precisely those pairs linked by a finite
sequence of steps from the two congruences. Indeed, translating
the sequence by meet or join with a fixed element preserves each
step, so the resulting equivalence is compatible. The only new
step contributed by $\bbeta$ links $a$ to $b$. Thus the join
merges the two endpoint blocks and leaves every other block
intact.

We can recover $\balpha$ from the result. Take the block that
contains $a,b$. Its intersection with $[0_S,a]$ is the former
block of $a$, and its intersection with $[b,1_S]$ is the former
block of $b$. This proves injectivity. To see that the universal
congruence is missed, recall our choice of an old element
incomparable with $c$. It lies in neither interval. Its block
therefore stays separate from the merged block. We have proved
$N_1>N_0$. Now \eqref{eq:case-three-count} gives
\[
 |\Con L|=2n-(N_1-N_0) <2n.
\]
In each of the three cases, \eqref{eq:one-ratio} gives the
strict decrease in density. This proves the lemma.
\end{proof}

The proof of \eqref{eq:case-three-count} used only the cover
conditions, so the formula also holds when $c$ is comparable
with every element of $L$. In that event, the edge $[a,b]$ is
the middle factor $C_2$ in a glued sum. For every pair of
congruences on the two outside factors, one congruence of $S$
separates $a,b$ and one identifies them. Thus $N_0=N_1$,
and the formula gives exactly $2n$ extensions in total.

\subsection*{Recovering the two blocks in an example}
Take the last lattice $N_6$ in Figure~\ref{fig:sequence} as $S$.
Subdivide its edge $[d,b]$, calling the new element $t$. On the
long arm, the three old interior elements satisfy $a<d<b$.
Let $\balpha$ have $\{a,d\}$ as its only nonsingleton block.
It separates the endpoints $d,b$ of the chosen edge. Joining it
with the congruence that collapses just $[d,b]$ produces the block
$\{a,d,b\}$. Intersect this block with $[0,d]$ and with $[b,1]$.
The two intersections recover $\{a,d\}$ and $\{b\}$.

In fact, just two of the seven congruences of $N_6$ separate $d,b$.
They leave $0,c,1$ in distinct singleton blocks and may either
collapse $[a,d]$ or leave it uncollapsed. The other five identify
$d,b$. Each of the first two congruences therefore extends in three
ways and each of the other five in one way. The new lattice has
$3\cdot2+5=11$ congruences. It falls three short of doubling the
old count, precisely the difference $N_1-N_0=5-2$.

\section{Proof of the Main Theorem}\label{sec:general}

The one-element lemma suggests deleting the elements of $L-S$ one
at a~time. A difficulty arises even in the eight-element Boolean
lattice. Take $L$ to be the lattice of all subsets of $\{1,2,3\}$,
and let $S$ consist of the empty set and the full set.
Can we make a first deletion? If we remove $\{1,2\}$, the remaining
set contains $\{1\}$ and $\{2\}$ but omits their union. If we
remove $\{1\}$, it contains $\{1,2\}$ and $\{1,3\}$ but omits
their intersection. Relabeling $1,2,3$ accounts for the other four
candidates. Every possible first deletion destroys closure.

\begin{lemma}\label{lem:deletion}
Let $L$ be a finite lattice of order at least two, and let $c\in L$.
Then $L-\{c\}$ is a sublattice if and only if $c$ is neither
join-reducible nor meet-reducible in $L$.
\end{lemma}

\begin{proof}
If $c$ is join-reducible, choose $u,v<c$ with $u\vee v=c$.
Deleting $c$ leaves $u$ and $v$ but removes their join. A meet of
two elements strictly above $c$ gives the dual obstruction.

Conversely, suppose that $L-\{c\}$ fails to be closed under join.
There are two of its elements $u,v$ whose join is the one missing
element $c$. Both are at most $c$, and both differ from $c$.
Thus $u,v<c$, and $c$ is join-reducible. Failure of meet closure
makes $c$ meet-reducible by the same argument in the dual lattice.
The remaining set is nonempty, as required.
\end{proof}

\begin{proof}[Proof of the \MainTheorem]
The inequality follows from \eqref{eq:companion-bound}. 

For $S=L$ the densities agree and the comparability condition holds vacuously.

Assume that $S$ is a proper sublattice.

\smallskip
\noindent\emph{Equal densities permit a deletion.}
Suppose the densities agree. They are positive, so the factor in
\eqref{eq:companion-bound} must be one. Hence
\begin{align*}
 j(L)&=j(S),\\
 m(L)&=m(S).
\end{align*}
A join-reducible element of $S$ remains join-reducible in $L$.
Its two smaller witnesses in $S$ have the same join in $L$.
We therefore have an inclusion of two finite sets of the same
size. The join-reducible elements of $L$ are exactly the
join-reducible elements of $S$. The same reasoning applies to
meet-reducible elements.

Choose \emph{any} $c\in L-S$. It belongs to neither of these two
sets. By Lemma~\ref{lem:deletion}, $T=L-\{c\}$ is a sublattice.
In the inclusions $S\subseteq T\subseteq L$, the density inequality
applies twice, giving
\[
  \cd(L)\leq\cd(T)\leq\cd(S).
\]
The two outside numbers are equal, hence $\cd(L)=\cd(T)$.
Apply Lemma~\ref{lem:one-element} to $T\subseteq L$. Its conclusion
says that $c$ is comparable with every element of $L$. In particular,
all the other elements of $L-S$ were still present when we tested
$c$. Since the choice of $c$ was arbitrary, this proves necessity.

\smallskip
\noindent\emph{Comparable new elements may be inserted in any order.}
Conversely, suppose that each element of $L-S$ is comparable with
every element of $L$. Choose any subset $T$ with
$S\subseteq T\subseteq L$. For comparable $x,y\in T$, their meet
and join are $x,y$ in some order and therefore belong to $T$.
For incomparable $x,y\in T$, neither can be a new element. Both
belong to $S$, so their meet and join lie in $S$. This proves that
$T$ is a sublattice.

List the elements of $L-S$ in any order as $c_1,\ldots,c_r$.
Put $T_0=S$, and for $1\leq i\leq r$ put
\[
 T_i=T_{i-1}\cup\{c_i\}.
\]
Each $T_i$ is a sublattice by the preceding paragraph.
The point $c_i$ is comparable with every element of $T_i$.
Lemma~\ref{lem:one-element} gives $\cd(T_i)=\cd(T_{i-1})$ at
every step. Starting with $T_0=S$ and ending with $T_r=L$ proves
sufficiency.
\end{proof}

\subsection*{The sublattices between $S$ and $L$}
The proof gives more than the equality of the two end densities.

\begin{corollary}\label{cor:intermediate}
Suppose that $S$ is a sublattice of $L$ with $\cd(L)=\cd(S)$,
and put $r=|L|-|S|$. There are exactly $2^r$ sublattices $T$
with $S\subseteq T\subseteq L$, counting the endpoints. They are
ordered by inclusion as the subsets of $L-S$. If $T$ contains
$k$ of the $r$ new elements, then
\[
 |\Con T|=2^k|\Con S|.
\]
\end{corollary}

\begin{proof}
For each subset $U$ of $L-S$, the proof shows that $T=S\cup U$
is a sublattice. We recover $U$ from $T$ by taking its elements
outside $S$. These two operations preserve inclusion, giving the
asserted correspondence. List the $k$ elements of $U$ first
in the construction of $T_i$. Each insertion preserves density
and doubles the congruence count.
\end{proof}

Return to the two squares in Figure~\ref{fig:glue}. Each subset of
$\{u,v,w\}$ gives a different intermediate sublattice. Choosing
just $v$ gives $2\cdot32=64$ congruences. Choosing $u$ and $w$
gives $4\cdot32=128$. Choosing all three gives $8\cdot32=256$.

The square illustrates why the count of intermediate sublattices
alone cannot decide equality. Take $S=\{0,1\}$ in $B_2$. Each
subset of the two atoms can be adjoined to $S$, giving all four
intermediate sublattices. The atoms are incomparable, and the
density drops from $1$ to $1/2$.

\section{Which edge labels force a loss?}\label{sec:labels}

When we subdivided the middle edge of the pentagon, one of its
congruences had three extensions and each of the other four had
one. Why are there more congruences in the second group? We return
to this question using the edge labels of Part~I.

For $u,v$ in a finite lattice $A$, write $\con_A(u,v)$ for the
least congruence identifying $u$ and $v$. If $u\prec_A v$, this
congruence is the \emph{label} of the edge $[u,v]$. A congruence
$\btheta$ collapses the edge precisely when its label lies below
$\btheta$ in $\Con A$.

\subsection*{Reading the labels of the pentagon}
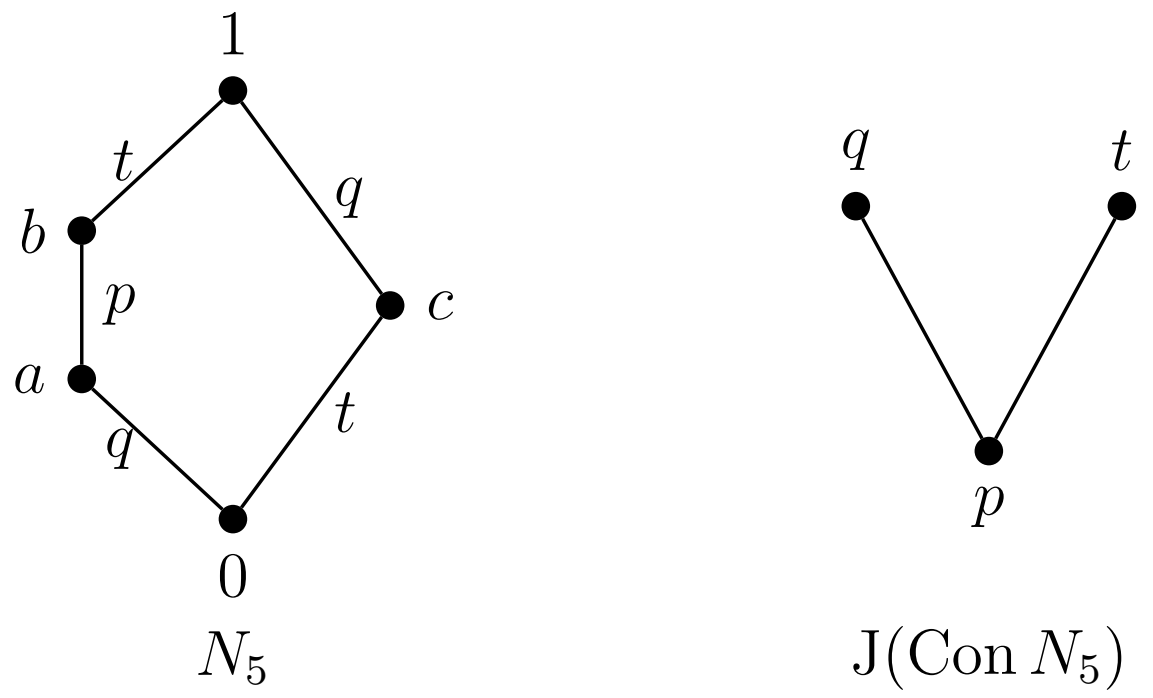
\begin{figure}[htbp]
\centering
\begin{tikzpicture}[x=1cm,y=.9cm]
 \node[latold,label=below:$0$] (z) at (0,0) {};
 \node[latold,label=left:$a$] (a) at (-1,1.03) {};
 \node[latold,label=left:$b$] (b) at (-1,2.12) {};
 \node[latold,label=right:$c$] (c) at (1.04,1.57) {};
 \node[latold,label=above:$1$] (v) at (0,3.15) {};
 \draw[latedge] (z)--node[midway,left] {$q$}(a)
     --node[midway,right] {$p$}(b)
     --node[midway,left] {$t$}(v);
 \draw[latedge] (z)--node[midway,right] {$t$}(c)
     --node[midway,right] {$q$}(v);
 \node at (0,-1.02) {$N_5$};
 \begin{scope}[xshift=5cm]
  \node[latold,label=below:$p$] (p) at (0,.5) {};
  \node[latold,label=above:$q$] (q) at (-.88,2.3) {};
  \node[latold,label=above:$t$] (r) at (.88,2.3) {};
  \draw[latedge] (q)--(p)--(r);
  \node at (0,-1.02) {$\Ji(\Con N_5)$};
 \end{scope}
\end{tikzpicture}
\caption{The edge labels of the pentagon and their order.
Collapsing an edge labeled $q$ or $t$ forces the edge labeled $p$
to collapse.}
\label{fig:label-order}
\end{figure}

Figure~\ref{fig:label-order} uses the letters $p,q,t$ of Part~I.
The label $p$ of the middle edge has just one nonsingleton block,
$\{a,b\}$, as we saw in Section~\ref{sec:examples}. To find the
label $q$ of $[0,a]$, start with $0\equiv a$. Joining with $c$
gives $c\equiv1$. Meeting this last pair with $b$ gives
$0\equiv b$. These identifications produce the two blocks
$\{0,a,b\}$ and $\{c,1\}$. They already form a congruence, so
they are exactly the blocks of $q$. Starting instead with
$c\equiv1$ gives $0\equiv a$ on meeting with $a$. Thus $[c,1]$
also has label $q$. Dually, $[0,c]$ and $[b,1]$ have the same
label $t$, with blocks $\{0,c\}$ and $\{a,b,1\}$. Both $q$ and $t$
collapse $[a,b]$. Of these two congruences, $q$ alone collapses
$[0,a]$, and $t$ alone collapses $[0,c]$.

\subsection*{Adding a minimal element to an order ideal}
For a finite lattice $D$, let $\Ji(D)$ denote the ordered set of
its \emph{join-irreducible} elements. These are the nonzero
elements that cannot be written as a join of two strictly smaller
elements. For a finite lattice $S$, the elements of
$P=\Ji(\Con S)$ are exactly the distinct edge labels of $S$
\cite[Lemma~1]{Freese1997}.

An \emph{order ideal} of $P$ is a subset containing, with each of
its elements, all smaller elements. Write $\Id(P)$ for the
lattice of order ideals under inclusion, counting the empty ideal.
Since $\Con S$ is distributive, the correspondence
\begin{align*}
  \btheta\longmapsto I(\btheta)=\{p\in P\mid p\leq\btheta\}
\end{align*}
is an isomorphism from $\Con S$ onto $\Id(P)$
\cite[Section~II.1]{GG11}. To see how the inverse works, take the
join of the elements of an ideal, using the equality congruence
for the empty join. Every congruence is a join of the
join-irreducibles below it. Indeed, a nonzero element that is
join-reducible splits into two smaller elements, and in a finite
lattice this process terminates. Why does taking the join of an
ideal $I$ introduce no new labels? In a distributive lattice,
a join-irreducible $p$ is \emph{join-prime}. If
$p\leq q_1\vee\cdots\vee q_k$, then
\begin{align*}
 p=(p\wedge q_1)\vee\cdots\vee(p\wedge q_k).
\end{align*}
Some $p\wedge q_i$ equals $p$. Thus $p\leq q_i$, and $q_i\in I$
implies $p\in I$. For $I$ empty, its join is zero and every label is
nonzero.

\begin{lemma}\label{lem:ideal-imbalance}
Let $p$ be a minimal element of a finite ordered set $P$. The
number of order ideals containing $p$ equals the number omitting
$p$ plus the number containing some element strictly above $p$. In particular, the two counts are equal if $p$
is maximal as well, and the first is larger whenever $p<q$ for
some $q\in P$.
\end{lemma}

\begin{proof}
Pair each ideal $I$ omitting $p$ with $I\cup\{p\}$. The latter
is an ideal because $p$ is minimal. The pairing is injective since
removing $p$ recovers $I$.

Which ideals containing $p$ have we missed? Let $K$ contain $p$.
If some $q\in K$ lies strictly above $p$, deleting $p$ leaves $q$
without one of its lower elements. If no such $q$ lies in $K$, then
$p$ is maximal in $K$ and deleting it leaves an ideal. This
describes the image and proves the count. Whenever $p<q$ in $P$,
the principal ideal $\{x\in P\mid x\leq q\}$ is among those missed.
\end{proof}

For the pentagon in Figure~\ref{fig:label-order}, the empty ideal
is the only ideal omitting $p$. Pair it with $\{p\}$. The three
ideals missed are $\{p,q\}$, $\{p,t\}$, and $\{p,q,t\}$.
Thus one congruence separates $a,b$ and four identify them.
Subdividing $[a,b]$ gives $3\cdot1+4=7$ congruences, three short
of the ten needed to preserve density. Each missed ideal accounts
for one of the three.

\subsection*{Finding a label strictly above the subdivided edge}
Return to Case~3 of Lemma~\ref{lem:one-element}. In $S$, the
element $b$ is the only upper cover of $a$, and $a$ the only
lower cover of $b$. In $L$, we have inserted $c$ between $a$ and
$b$. The congruence $\bbeta=\con_S(a,b)$ has only one
nonsingleton block, $\{a,b\}$, as proved in that case.
Splitting this block gives the equality congruence. Thus
$\bbeta$ covers the equality congruence in $\Con S$ and is
minimal in $P=\Ji(\Con S)$. Compare G.~Cz\'edli
\cite[Lemma~4.3]{GC25a}.

Suppose $y\in S$ is incomparable with $c$. We shall find an edge
in $S$ whose label lies strictly above $\bbeta$. The cover
conditions show that $y$ is incomparable with both $a$ and $b$.
Moreover, $a\vee y>a$, so $a\vee y\geq b$. It follows that
$a\vee y=b\vee y$. Put
\[
  \blambda=\con_S(a\wedge y,y).
\]
Join the defining pair with $a$ and then, separately, with $b$.
This gives
\begin{align*}
 a&\equiv a\vee y\pmod{\blambda},\\
 b&\equiv b\vee y\pmod{\blambda}.
\end{align*}
The two right-hand elements coincide, so
$\bbeta\leq\blambda$.

It remains to locate an edge carrying a suitable label.
Choose a covering chain
\[
 a\wedge y=z_0\prec_S z_1\prec_S\cdots\prec_S z_k=y.
\]
Its endpoints are distinct since $y\not\leq a$. A congruence
collapsing those endpoints collapses each edge by convexity.
Conversely, collapsing all the edges identifies the endpoints by
transitivity. Hence
\[
  \blambda=\bigvee_{i=1}^{k}\con_S(z_{i-1},z_i).
\]
By join-primality, at least one label in this join lies above or
equals $\bbeta$. Could it equal $\bbeta$? The endpoints of its
edge would then be $a,b$, the only distinct elements identified
by $\bbeta$. But every vertex of the chain is at most $y$, and
$b\not\leq y$. We have found a label strictly above $\bbeta$.

Recall that $N_0$ counts the congruences separating $a,b$, and
$N_1$ counts those identifying them. Their ideals respectively
omit and contain $\bbeta$. By the exact count
\eqref{eq:case-three-count},
\begin{align*}
  2|\Con S|-|\Con L|=N_1-N_0.
\end{align*}
By Lemma~\ref{lem:ideal-imbalance}, this difference counts the
ideals containing a label strictly above $\bbeta$.
The edge just found supplies such a label, so the difference is
positive.

\section{Compatible quasiorder density}\label{sec:quasiorders}

On the two-element chain, a congruence either identifies $0$ and $1$
or keeps them distinct. A quasiorder has two choices to make.
It may contain the pair $(0,1)$, and it may contain the pair $(1,0)$.
The four possibilities give equality, the lattice order, its reverse,
and the universal relation. Each is compatible with meet and join.

A \emph{quasiorder} $\rho$ is a reflexive, transitive relation.
It is \emph{compatible} on a lattice $A$ if, whenever
$x\mathrel\rho y$ and $u\mathrel\rho v$, we have
\begin{align*}
 x\wedge u&\mathrel\rho y\wedge v,\\
 x\vee u&\mathrel\rho y\vee v.
\end{align*}
Write $\Quo A$ for the lattice of compatible quasiorders ordered by
inclusion. A theorem of G.~Cz\'edli and L.~Szab\'o
\cite[Theorem~1]{CzedliSzabo} describes the two choices for a general
lattice. One congruence records the upward pairs, and a second
congruence records the downward pairs. In particular,
\begin{equation}\label{eq:quasiorder-product}
 \Quo A\cong\Con A\times\Con A.
\end{equation}
We give the correspondence, since it explains why the congruence
density enters the count twice.

\subsection*{From two congruences to a quasiorder}

Take congruences $\balpha,\bbeta$ of $A$. Define
$x\mathrel{\rho_{\balpha,\bbeta}}y$ by the two conditions
\begin{align*}
 [x]_{\balpha}&\geq [y]_{\balpha}\quad\text{in } A/\balpha,\\
 [x]_{\bbeta}&\leq [y]_{\bbeta}\quad\text{in } A/\bbeta.
\end{align*}
Each quotient inequality is reflexive and transitive. Both are
preserved by meet and join, since the quotient maps preserve these
operations and the operations are isotone. Their conjunction is
therefore a compatible quasiorder.

Take $u\leq v$. The quotient maps preserve this inequality.
To have $u\mathrel{\rho_{\balpha,\bbeta}}v$, we need the reverse
inequality in $A/\balpha$, so the two $\balpha$-classes must coincide.
The two directions therefore have the following tests.
\begin{align*}
 u\mathrel{\rho_{\balpha,\bbeta}}v
   &\text{ is equivalent to } u\equiv v\pmod{\balpha},\\
 v\mathrel{\rho_{\balpha,\bbeta}}u
   &\text{ is equivalent to } u\equiv v\pmod{\bbeta}.
\end{align*}

The square $B_2$ illustrates what the tests tell us about
\emph{incomparable} elements. Use the atoms $a,c$ of
Figure~\ref{fig:sequence}. Give $\balpha$ the blocks
$\{0,c\}$ and $\{a,1\}$, and give $\bbeta$ the blocks
$\{0,a\}$ and $\{c,1\}$. We can go down from $a$ to $0$ because
$a\equiv0\pmod{\bbeta}$. We can then go up from $0$ to $c$ because
$0\equiv c\pmod{\balpha}$. Transitivity gives
$a\mathrel{\rho_{\balpha,\bbeta}}c$. The reverse pair fails because,
in $B_2/\balpha$, the class of $c$ lies strictly below the class of $a$.

\subsection*{Recovering the two congruences}

Let $\rho$ be a compatible quasiorder. For which $x,y$ should
we put $x\equiv y\pmod{\balpha}$? If $x\leq y$, the upward
test calls for $x\mathrel\rho y$. For arbitrary $x,y$, define
$x\equiv y\pmod{\balpha}$ if they have a common upper bound $w$
such that
\begin{align*}
 x&\mathrel\rho w,\\
 y&\mathrel\rho w.
\end{align*}
This agrees with the upward test on comparable elements.
Indeed, if $x\leq y$ and $x\mathrel\rho y$, take $w=y$.
Conversely, meeting $x\mathrel\rho w$ with $y$ gives
$x\mathrel\rho y$.

We verify that $\balpha$ is a congruence. Reflexivity and symmetry
follow from the definition. For transitivity, suppose $w$ is a common
upper bound as above for $x,y$, and $v$ is one for $y,z$.
Joining $y\mathrel\rho v$ with $w$ gives
$w\mathrel\rho w\vee v$, since $y\leq w$. Joining
$y\mathrel\rho w$ with $v$ gives $v\mathrel\rho w\vee v$.
It follows that $x$ and $z$ both reach $w\vee v$ by $\rho$.
This common upper bound proves $x\equiv z\pmod{\balpha}$.

For compatibility, suppose the pairs $x,y$ and $u,v$ have common
upper bounds $w$ and $t$, respectively, as in the definition.
Then $x\wedge u$ and $y\wedge v$ lie below $w\wedge t$.
Both are related to $w\wedge t$ by compatibility of $\rho$.
Hence $x\wedge u\equiv y\wedge v\pmod{\balpha}$.
Using $w\vee t$ gives $x\vee u\equiv y\vee v\pmod{\balpha}$
in the same way. This proves compatibility with both operations.

Apply this construction to the reverse quasiorder to obtain
$\bbeta$. For $u\leq v$, this gives $u\equiv v\pmod{\bbeta}$
precisely when $v\mathrel\rho u$. Our two congruences therefore
recover $\rho$ on all comparable pairs. They are unique, since
$x\equiv y$ in any congruence precisely when $x$ and $y$ are
each congruent to $x\wedge y$.

To recover $\rho$ on an arbitrary pair $x,y$, put $m=x\wedge y$.
Meeting $x\mathrel\rho y$ first with $x$ and then with $y$ gives
$x\mathrel\rho m$ and $m\mathrel\rho y$. Conversely, these
two pairs give $x\mathrel\rho y$ by transitivity. Thus
\begin{equation}\label{eq:quasiorder-meet-test}
 x\mathrel\rho y
 \text{ is equivalent to }
 x\equiv m\pmod{\bbeta}\ \text{ and }\ m\equiv y\pmod{\balpha}.
\end{equation}
This proves that $\rho=\rho_{\balpha,\bbeta}$. It also shows that
enlarging either congruence enlarges the resulting relation.
In the reverse direction, enlarging $\rho$ preserves every common
upper bound used to define the two congruences. We have the order
isomorphism in~\eqref{eq:quasiorder-product}.

There is also an extension count. Let $S$ be a sublattice of $L$,
and let $\balpha,\bbeta$ be congruences of $S$.
To extend $\rho_{\balpha,\bbeta}$ to $L$, choose one extension of
$\balpha$ and one of $\bbeta$. Indeed, the meet in
\eqref{eq:quasiorder-meet-test} is the same in $S$ and $L$.
Thus restricting a quasiorder to $S$ restricts its two congruences
to $S$, and the correspondence gives exactly
$e(\balpha)e(\bbeta)$ extensions. For example, insert $c$ between the
endpoints of $C_2$. Equality on $C_2$ has three congruence
extensions, and the universal congruence has one. The four
quasiorders on $C_2$ listed at the start of this section therefore
have $9$, $3$, $3$, and $1$ extensions, respectively. These account
for all $16$ compatible quasiorders of $C_3$.

\subsection*{Counting compatible quasiorders}

The chain $C_n$ has $2^{n-1}$ congruences. Taking an ordered pair
of them gives $4^{n-1}$ compatible quasiorders. Following
G.~Cz\'edli \cite{GC25a}, divide the number of compatible
quasiorders of $A$ by the number for a chain of the same order.
By~\eqref{eq:quasiorder-product}, the resulting
\emph{quasiorder density} satisfies
\[
 \qd(A)=\frac{|\Quo A|}{4^{|A|-1}}=\left(\frac{|\Con A|}{2^{|A|-1}}\right)^2
=\cd(A)^2.\label{eq:quasiorder-square}
\]

\begin{corollary}\label{cor:quasiorder}
Let $S$ be a sublattice of a finite lattice $L$. Then
\[
 \qd(L)\leq 2^{-2\max(\difj,\difm)}\qd(S)\leq\qd(S).
\]
Equality $\qd(L)=\qd(S)$ holds if and only if every element of
$L-S$ is comparable with every element of $L$.
\end{corollary}

\begin{proof}
Square the bound~\eqref{eq:companion-bound} and
use~\eqref{eq:quasiorder-square}. The densities are positive,
so their squares agree exactly when the densities agree.
The \MainTheorem{} gives the equality criterion.
\end{proof}

\begin{samepage}
Return to the two extensions of the square from the introduction.
The square has $4^2=16$ compatible quasiorders, so its density is
$16/4^3=1/4$. Adjoining a new top gives $8^2=64$ compatible
quasiorders and density $64/4^4=1/4$. Subdividing an upper edge
gives the pentagon, with $5^2=25$ compatible quasiorders and density
$25/4^4=25/256$.\par
\end{samepage}

\begingroup
\small
\raggedright

\endgroup
\end{document}